\documentclass{amsart}
\usepackage{amsmath}
\usepackage{amssymb}
\usepackage{amsthm}

\usepackage{orcidlink}

\theoremstyle{definition}
\newtheorem{definition}{Definition}[section]
\newtheorem{proposition}[definition]{Proposition}
\newtheorem{remark}[definition]{Remark}
\newtheorem{theorem}[definition]{Theorem}

\newtheorem{corollary}[definition]{Corollary}

\DeclareMathOperator{\Spec}{Spec}
\DeclareMathOperator{\Max}{Max}
\DeclareMathOperator{\Id}{Id}
\DeclareMathOperator{\Ann}{Ann}
\DeclareMathOperator{\Supp}{Supp}
\DeclareMathOperator{\MaxSupp}{MaxSupp}

\DeclareMathOperator{\Ass}{Ass}

\DeclareMathOperator{\wAss}{\widetilde{Ass}}

\DeclareMathOperator{\sml}{sml}
\DeclareMathOperator{\ord}{ord}

\begin{document}
	
\title{On small elements and weakly associated primes in semimodules}
\author{Peyman Nasehpour\orcidlink{0000-0001-6625-364X}}
	
\curraddr{Academic Advisor and Education Mentor\\ Education Department\\ The New York Academy of Sciences\\ New York, NY, USA}
	
\email{nasehpour@gmail.com}

\subjclass{06F25, 16Y60, 40A05, 40J05}
\keywords{semirings, support of semimodules, small elements, zero-divisors, weakly associated primes}
\date{\today}
\subjclass[2020]{16Y60, 13A15, 13C99, 16Y30}
	
\maketitle

\begin{abstract}
	This paper develops supports, zero-divisors, and weakly associated prime ideals for semimodules over commutative semirings, extending classical module theory. We introduce small elements of a semiring with respect to a semimodule--generalizing Golan's small elements and Yassemi's $N'$--and connect them to the Jacobson radical and the union of maximal elements of support. Analogous to module theory, weakly associated primes lie in the support, and coincide with the usual associated primes under Noetherian hypotheses. A central result characterizes zero-divisors as the union of weakly associated primes, resolving the classical identity for arbitrary semimodules. We also prove some results under monoid semimodule extensions, including preservation of weakly associated primes for weak Gaussian semirings and finite-union stability.
\end{abstract}
	
\section{Introduction}

Semirings and semimodules have applications in theoretical computer science \cite{HebischWeinert1993}, optimization theory \cite{Golan1999}, and algebraic geometry \cite{Rowen2026}. Motivated by this task, we investigate the supports of semimodules, small elements, zero-divisors, and weakly associated prime ideals. We establish new results that extend classical commutative algebra while addressing the challenges occasionally posed by the lack of additive inverses in semirings.

In this paper, a semiring $S$ is an algebraic structure where $(S, +, 0)$ and $(S, \cdot, 1)$ are commutative monoids, multiplication distributes over addition, and $0 \cdot a = 0$ for all $a \in S$. A nonempty subset $I \subseteq S$ is an ideal if $a+b, sa \in I$ for all $a,b \in I$ and $s \in S$. An ideal $I$ is subtractive if $a+b, a \in I$ implies $b \in I$ for all $a,b \in S$, and proper if $I \neq S$. We denote the sets of all ideals, prime ideals (proper ideals where $ab \in \mathfrak{p}$ implies $a \in \mathfrak{p}$ or $b \in \mathfrak{p}$), and maximal ideals of $S$ by $\Id(S)$, $\Spec(S)$, and $\Max(S)$, respectively.

An $S$-semimodule is a commutative monoid $(M, +, 0_M)$ equipped with a scalar multiplication $S \times M \to M$ satisfying the following axioms for all $s, t \in S$ and $m, n \in M$:
\begin{enumerate}
	\item $s(m + n) = sm + sn$,
	\item $(s + t)m = sm + tm$ and $(st)m = s(tm)$,
	\item $1 \cdot m = m$ and $0_S \cdot m = 0_M = s \cdot 0_M$.
\end{enumerate}
A nonempty subset $N \subseteq M$ closed under these operations is an $S$-subsemimodule. The cyclic subsemimodule generated by $m \in M$ is $(m) = Sm = \{sm \mid s \in S\}$. The annihilator of this cyclic subsemimodule is the ideal given by $\Ann(Sm) = \{s \in S \mid sm = 0_M\}$. The support of an $S$-semimodule $M$, defined as
\[\Supp(M)=\{\mathfrak{p}\in\Spec(S)\mid \mathfrak{p}\supseteq \Ann(Sm)\text{ for some }m\in M\},\] serves as our foundational tool. In Theorems \ref{Suppupwardclosed} and \ref{Supplocalization}, we prove the semimodule analog of the classical characterization
\[\Supp(M)=\bigcup_{m\in M}V(\Ann(Sm))=\{\mathfrak{p}\in\Spec(S)\mid M_{\mathfrak{p}}\neq 0\},\] establishing that the support of any nonzero semimodule is nonempty. Finally, in Theorem \ref{dualzerodivisorssubsetunionmaxsupp}, we generalize Yassemi's result by proving that $W_S(M) \subseteq N_S(M)$, where $W_S(M) = \{s \in S \mid sM \neq M\}$ and $N_S(M)$ denotes the union of all elements in $\MaxSupp(M)$. Our proof provides an alternative approach without relying on quotient theory. Yassemi \cite[Theorem 2.7]{Yassemi1995} proved that $W_R(M) \subseteq Z_R(M)$ for any injective $R$-module $M$. Generalizing this containment to injective semimodules (cf. Theorem \ref{injectivesemimodules}) necessitates the set \[
Z^*_S(M)=\{s\in S\mid sm_1=sm_2\text{ for some }m_1\neq m_2\},
\] introduced in Definition \ref{generalizedzerodivisor}. In \cite[Lemma 2.3(b)]{Yassemi1995}, they also proved that if $M$ is a finitely generated $R$-module, then $J_R(R) \subseteq W_R(M)$. Using similar techniques in their proof and the Nakayama Lemma for content modules (Theorem \ref{NAKforcontentmodules}), we prove its counterpart for content modules. Note that since every projective module is a content module (see \cite[Corollary 1.4]{OhmRush1972}), we have $	J_R(R) \subseteq W_R(M)$ for all projective modules (see Corollary \ref{Yassemicontentmodules}).

In Section \ref{sec:smallelements}, we introduce small elements of a semiring $S$ with respect to an $S$-semimodule $M$:
	\[
	\sml_S(M)=\{x\in N_S(M)\mid x+N_S(M)\subseteq N_S(M)\}.
	\] This concept generalizes both Golan's small elements of a semiring and Yassemi's module-theoretic $N'(M)$. In Theorem \ref{smallelementsthm}, we show that \[J_S(M) \subseteq \sml_S(M) \subseteq N_S(M)\] for all $S$-semimodules $M$ and then we prove that if $M$ is semi-local and the maximal ideals in its support are subtractive, then $J_S(M)=\sml_S(M)$. After this, we illustrate through explicit examples (Remark \ref{smallelementscontainmentstrict}) that both containments can be strict.
	
	Finally, Section \ref{sec:weaklyassociated} develops the theory of weakly associated prime ideals for semimodules, which are defined as prime ideals minimal over the annihilator of a cyclic subsemimodule. Proposition \ref{wAsssubsetSupp} establishes that $\wAss_S(M) \subseteq \Supp(M)$, and then, in Theorem \ref{NoetherianAssequalswAss}, we prove that $\Ass_S(M)$ and $\wAss_S(M)$ coincide when the semiring $S$ is Noetherian. Theorem \ref{polynomialwass} demonstrates that under monoid semimodule extensions, subtractive weakly associated primes extend to weakly associated primes. Consequently, if $S$ is a weak Gaussian semiring, $M$ is an $S$-semimodule, and $\Gamma$ is a commutative, cancellative, and torsion-free monoid, then $\mathfrak{p}[\Gamma] \in \wAss_{S[\Gamma]}(M[\Gamma])$ for every $\mathfrak{p} \in \wAss_S(M)$ (Corollary \ref{weakgaussianpolynomialwass}). In Theorem \ref{characterizationzdviawass}, we extend Bourbaki's fundamental characterization to show that: \[Z_S(M)=\bigcup_{\mathfrak{p}\in\wAss_S(M)}\mathfrak{p}.\] Concluding the paper, in Theorem \ref{monoidzerodivisorsfiniteunion}, we show that if $M$ is an $S$-semimodule, $\Gamma$ is a commutative, cancellative, torsion-free monoid, and $Z_S(M)=\bigcup_{i=1}^n \mathfrak{p}_i$ for subtractive primes $\mathfrak{p}_i\in\wAss_S(M)$, then: \[Z_{S[\Gamma]}(M[\Gamma])=\bigcup_{i=1}^n \mathfrak{p}_i[\Gamma].\]
	
\section{Support of semimodules}\label{sec:semimodulesupport}
	
Following the definition of support in module theory, we define the support of an $S$-semimodule $M$ as follows: 
	
\begin{definition}\label{supportsemimoduledef}
Let $S$ be a semiring and $M$ an $S$-semimodule. The support of $M$, denoted by $\Supp(M)$, is defined as the set of all prime ideals of $S$ containing the annihilator of some cyclic subsemimodule of $M$:
		\[
		\Supp(M) = \{\mathfrak{p} \in \Spec(S) \mid \mathfrak{p} \supseteq \Ann(Sm), \text{ for some } m \in M\}.
		\]
\end{definition} 

\begin{theorem}\label{Suppupwardclosed}
Let $M$ be an $S$-semimodule. For each $m\in M$, define
	\[
	V(\Ann(Sm))
	=
	\{\mathfrak p\in\Spec(S)\mid \mathfrak p \supseteq \Ann(Sm)\}.
	\]
	Then the following hold:
	\begin{enumerate}
		\item $\Supp(M)=\bigcup_{m\in M}V(\Ann(Sm))$.
		\item $\Supp(M)\neq\emptyset$ whenever $M\neq\{0\}$.
		\item $\Supp(M)$ is upward closed in $\Spec(S)$.
	\end{enumerate}
\end{theorem}

\begin{proof}
The proof proceeds as follows:

\begin{enumerate}
	\item Observe that \[
	\mathfrak p\in\Supp(M)\iff \exists m\in M:\Ann(Sm)\subseteq\mathfrak p
	\iff \mathfrak p\in \bigcup_{m\in M}V(\Ann(Sm)).
	\]
	\item If $M\neq0$, choose $0\neq m\in M$. Then $1\notin\Ann(Sm)$, so $\Ann(Sm)$ is proper. Hence it is contained in a maximal (and hence prime) ideal $\mathfrak p$, and by definition, $\mathfrak p\in\Supp(M)$.
	\item Let $\mathfrak p\in\Supp(M)$ and $\mathfrak q\supseteq\mathfrak p$ be prime. There exists $m$ with \[\Ann(Sm)\subseteq\mathfrak p\subseteq\mathfrak q,\] hence $\mathfrak q\in\Supp(M)$.
\end{enumerate}
This completes the proof.
\end{proof}
 
\begin{theorem}\label{primeinmaxsupp}
	Every prime ideal in $\Supp(M)$ is contained in some maximal element of $\Supp(M)$.
\end{theorem}

\begin{proof}
	Let $\mathfrak{p} \in \Supp(M)$. Consider the set
	\[
	\Sigma = \{\, \mathfrak{q} \in \Supp(M) \mid \mathfrak{p} \subseteq \mathfrak{q} \,\}.
	\]
	Since $\mathfrak{p} \in \Sigma$, it is non-empty. Partially order $\Sigma$ by inclusion. Let $\{\mathfrak{q}_\alpha\}$ be a chain in $\Sigma$. Then $\mathfrak{q} = \bigcup \mathfrak{q}_\alpha$ is a prime ideal of $S$. Since $\mathfrak{p} \in \Supp(M)$, there exists $m \in M$ with $\Ann(Sm) \subseteq \mathfrak{p} \subseteq \mathfrak{q}$, so $\mathfrak{q} \in \Supp(M)$. Thus $\Sigma$ has a maximal element by Zorn's Lemma, which is a maximal element of $\Supp(M)$ containing $\mathfrak{p}$.
\end{proof}

Recall that if $W = S \setminus \mathfrak{p}$ for some $\mathfrak{p} \in \Spec(S)$, then the localization $M_{\mathfrak{p}}$ is the set of equivalence classes on $M \times W$ under the relation
\[
(m,s) \sim (n,t)
\iff
\exists\, u \in W \text{ such that } u(tm)=u(sn).
\]
The elements of $M_{\mathfrak{p}}$ are denoted by fractions $\frac{m}{s}$. As in the case of modules, one verifies that $S_{\mathfrak{p}}$ is a local semiring (that is, it has a unique maximal ideal, namely $\mathfrak{p}S_{\mathfrak{p}}$) and that $M_{\mathfrak{p}}$ is naturally an $S_{\mathfrak{p}}$-semimodule.

\begin{theorem}\label{Supplocalization}
Let $M$ be an $S$-semimodule. For any $\mathfrak{p} \in \Spec(S)$, $\mathfrak{p} \in \Supp(M)$ if and only if $M_{\mathfrak{p}} \neq 0$. In other words, \[\Supp(M) = \{\mathfrak{p} \in \Spec(S) : M_{\mathfrak{p}} \neq 0\}.\] 
\end{theorem}

\begin{proof}
Suppose $\mathfrak{p}\in\Supp(M)$. Then there exists $m\in M$ such that $\Ann(Sm)\subseteq\mathfrak{p}$. Hence, for every $u\in S\setminus\mathfrak{p}$, we have $um\neq 0$, so $\frac{m}{1}\neq\frac{0}{1}$ in $M_{\mathfrak{p}}$. Therefore, $M_{\mathfrak{p}}\neq 0$.
	
Conversely, suppose $M_{\mathfrak{p}}\neq 0$. Then $\frac{m}{1}\neq\frac{0}{1}$ for some $m\in M$. By the definition of localization, $um\neq 0$ for every $u\in S\setminus\mathfrak{p}$. Thus,
	\[
	\Ann(Sm)\cap(S\setminus\mathfrak{p})=\emptyset,
	\]
	which is equivalent to $\Ann(Sm)\subseteq\mathfrak{p}$. Hence, $\mathfrak{p}\in\Supp(M)$.
\end{proof}

\begin{remark}
In \cite[Definition~1.12]{Yassemi1995}, the set \[W_R(M)=\{r\in R \mid M \xrightarrow{r\cdot} M \text{ is not surjective}\},\] which is equal to $\{r\in R \mid rM\neq M\}$, was introduced by Yassemi as a dual notion to the classical set of zero-divisors of a ring $R$ on $M$. Motivated by this definition, the corresponding set $W_S(M)$ for semimodules is defined as follows:
\end{remark}

\begin{definition}
Let $M$ be an $S$-semimodule. Denote by $\MaxSupp(M)$ the set of maximal elements of $\Supp(M)$. Define
	\[
	J_S(M)=\bigcap_{\mathfrak{p}\in\MaxSupp(M)}\mathfrak{p},\qquad
	N_S(M)=\bigcup_{\mathfrak{p}\in\MaxSupp(M)}\mathfrak{p},
	\]
	and $W_S(M)=\{s\in S\mid sM\neq M\}$.
\end{definition}

\begin{proposition}\label{MaxSuppisMax}
	Let $M$ be an $S$-semimodule. Then \[\Max(S) \cap \Supp(M) \subseteq \MaxSupp(M) \subseteq \Max(S).\] Moreover, all elements of $N_S(M)$ and $W_S(M)$ are multiplicatively non-invertible; that is,
	\[
	N_S(M) \subseteq N_S(S) \quad \text{and} \quad  W_S(M) \subseteq N_S(S).
	\]
\end{proposition}

\begin{proof}
	Let $\mathfrak{m} \in \Max(S) \cap \Supp(M)$. Since $\mathfrak{m}$ is maximal in $S$, no prime ideal of $S$ strictly contains it; hence it is maximal in $\Supp(M)$. Therefore, $\mathfrak{m} \in \MaxSupp(M)$. Now, let $\mathfrak{p} \in \MaxSupp(M)$. If $\mathfrak{p} \subseteq \mathfrak{m}$ for some $\mathfrak{m} \in \Max(S)$, then $\mathfrak{m} \in \Supp(M)$ since $\Supp(M)$ is upward closed (Theorem \ref{Suppupwardclosed}). By the maximality of $\mathfrak{p}$ in $\Supp(M)$, we obtain $\mathfrak{p} = \mathfrak{m}$. Hence, $\MaxSupp(M) \subseteq \Max(S)$.
	
	For proving $N_S(M) \subseteq N_S(S)$, let $s \in N_S(M)$. Then $s \in \mathfrak{p}$ for some $\mathfrak{p} \in \MaxSupp(M) \subseteq \Max(S)$. Since $\mathfrak{p}$ is a maximal ideal, it is contained in the union of all maximal ideals of $S$, which is $N_S(S)$. Thus $s \in N_S(S)$, so $N_S(M) \subseteq N_S(S)$.
	
	Finally, let $s \in W_S(M)$, which implies $sM \neq M$. Suppose for contradiction that $s \notin N_S(S)$. Then $s$ is a unit of $S$, so there exists $t \in S$ such that $st = 1$. For any $m \in M$, we have 
	\[
	m = 1 \cdot m = (st)m = s(tm) \in sM,
	\]
	which shows $M \subseteq sM$. Since the reverse inclusion $sM \subseteq M$ always holds, we obtain $sM = M$, a contradiction. Hence $s \in N_S(S)$, and therefore $W_S(M) \subseteq N_S(S)$.
\end{proof}

\begin{theorem}\label{dualzerodivisorssubsetunionmaxsupp}
Let $M$ be an $S$-semimodule. Then $W_S(M) \subseteq N_S(M)$.
\end{theorem}

\begin{proof}
	Let $s \notin N_S(M)$. By definition, this means $s \notin \mathfrak{p}$ for every $\mathfrak{p} \in \MaxSupp(M)$. Let $\mathfrak{m} \in \Max(S)$. There are two distinct cases for $\mathfrak{m}$:
	
	\begin{enumerate}
		\item $\mathfrak{m} \notin \Supp(M)$: By Theorem \ref{Supplocalization}, we have $M_{\mathfrak{m}} = 0$. Therefore, scalar multiplication by $s$ trivially gives $sM_{\mathfrak{m}} = M_{\mathfrak{m}} (= 0)$.
		
		\item $\mathfrak{m} \in \Supp(M)$: Then clearly, $\mathfrak{m} \in \MaxSupp(M)$. Because we assumed $s \notin N_S(M)$, we know $s \notin \mathfrak{m}$. Therefore, the fraction $\frac{s}{1}$ is a unit in the localized semiring $S_{\mathfrak{m}}$. Multiplying the semimodule $M_{\mathfrak{m}}$ by a unit is a bijective mapping, meaning $sM_{\mathfrak{m}} = M_{\mathfrak{m}}$.
	\end{enumerate} In both cases, we have established that $sM_{\mathfrak{m}} = M_{\mathfrak{m}}$ for every maximal ideal $\mathfrak{m}$ of $S$. Now, let $m \in M$ be any arbitrary element. It follows that the fraction $\frac{m}{1}$ belongs to $sM_{\mathfrak{m}}$ for every maximal ideal $\mathfrak{m}$ of $S$. This means we can write $\frac{m}{1} = \frac{sm'}{t}$ for some $m' \in M$ and some $t \in S \setminus \mathfrak{m}$. Therefore by the definition of localization, $(m,1) \sim (sm',t)$ means there exists an element $u \in S \setminus \mathfrak{m}$ such that \[u(tm) = u(1 \cdot sm') = s(um') \in sM.\]
	Let $v = ut$. Because $u,t \notin \mathfrak{m}$ and $\mathfrak{m}$ is prime, their multiplication $v \notin \mathfrak{m}$. Thus we have successfully found an element $v \notin \mathfrak{m}$ such that $vm \in sM$.
	
	For the element $m \in M$, define \[I_m = [sM :_S Sm] = \{x \in S \mid xm \in sM\}\] which is an ideal of $S$. In above, for every maximal ideal $\mathfrak{m} \in \Max(S)$, we found an element $v \in I_m$ such that $v \notin \mathfrak{m}$. This proves that the ideal $I_m$ is not contained in any maximal ideal of $S$. Therefore, it cannot be a proper ideal. Consequently, $I_m = S$ and in particular, $1 \in I_m$. By the definition of $I_m$, this implies that $m \in sM$. Since $m$ was chosen arbitrarily from $M$, this proves that $M \subseteq sM$. Because the reverse inclusion $sM \subseteq M$ is always true, we arrive at $sM = M$ which means $s \notin W_S(M)$. Hence, the containment $W_S(M) \subseteq N_S(M)$, as claimed.
\end{proof}

\begin{remark}
The module-theoretic analogue of Theorem \ref{dualzerodivisorssubsetunionmaxsupp} is due to Siamak Yassemi (see Theorem 2.4 in \cite{Yassemi1998}). Our proof, however, provides an alternative approach that bypasses quotient theory.
\end{remark}

\begin{definition}\label{generalizedzerodivisor}
Let $M$ be an $S$-semimodule. We define $Z^*_S(M)$, as the set of elements in $S$ for which the scalar multiplication map is not injective, i.e.,
	\[Z^*_S(M) = \{s \in S \mid sm_1 = sm_2 \text{ for some } m_1, m_2 \in M \text{ with } m_1 \neq m_2\}.\]
\end{definition}

\begin{remark}
It is clear that $Z_S(M) \subseteq Z^*_S(M)$.
\end{remark}

Recall that	an $S$-semimodule $M$ is said to be injective if for every $S$-semimodule $B$, every subsemimodule $A \subseteq B$, and every $S$-semimodule homomorphism $\varphi: A \rightarrow M$, there exists an $S$-semimodule homomorphism $\psi: B \rightarrow M$ that extends $\varphi$ (that is, $\psi(a) = \varphi(a)$ for all $a \in A$) \cite{Ilin2008}.

\begin{theorem}\label{injectivesemimodules}
Let $M$ be an injective $S$-semimodule. Then $W_S(M) \subseteq Z^*_S(M)$.
\end{theorem}

\begin{proof}
Suppose $s \notin Z^*_S(M)$. Then the scalar multiplication map $m \mapsto sm$ is injective. Thus, the assignment $\varphi(sm) = m$ defines an $S$-semimodule homomorphism $\varphi: sM \to M$. Because $M$ is injective, $\varphi$ extends to a homomorphism $\psi: M \to M$. For any $m \in M$, we have \[m = \varphi(sm) = \psi(sm) = s\psi(m) \in sM,\] which implies $M = sM$, i.e., $s \notin W_S(M)$. Hence, $W_S(M) \subseteq Z^*_S(M)$, as claimed.
\end{proof}

\begin{remark}
For any injective $R$-module $M$, Keivan Mohajer's theorem states that $W_R(M) \subseteq Z_R(M)$ (see Theorem 2.7 and Acknowledgement in \cite{Yassemi1995}). Generalizing this containment to injective semimodules necessitates introducing $Z^*_S(M)$ in Definition \ref{generalizedzerodivisor}.
\end{remark}

Recall that if $R$ is a commutative ring with identity, and $M$ a unitary $R$-module, the content function is defined as
\[
c: M \longrightarrow \Id(R), \quad c(x) = \bigcap \{ I \mid I \in \Id(R) \text{ and } x \in IM \}.
\]
Then $M$ is called a content $R$-module if $x \in c(x)M$ for all $x \in M$ \cite{OhmRush1972}.

\begin{theorem}[Nakayama Lemma for Content Modules \cite{Nasehpour2008, Nasehpour2011}]\label{NAKforcontentmodules}
Let $M$ be a content $R$-module and let $J_R(R)$ be the Jacobson radical of $R$. If $I \subseteq J_R(R)$ is an ideal such that $IM = M$, then $M = (0)$.
\end{theorem}

\begin{proof}
Let $x \in M$. Since $M$ is a content $R$-module, $x \in c(x)M$. Because $IM = M$, we have $x \in c(x)IM$, which implies $c(x) \subseteq c(x)I$. Since $c(x)$ is a finitely generated ideal of $R$ \cite{OhmRush1972}, the classical Nakayama Lemma gives $c(x) = (0)$. Hence $x = 0$. As $x$ was arbitrary, $M = (0)$.
\end{proof}

\begin{corollary}\label{Yassemicontentmodules}
	Let $M$ be a nonzero content $R$-module. Then
	\[
	J_R(R) \subseteq W_R(M).
	\]
	In particular, this containment holds for nonzero projective modules.
\end{corollary}

\begin{proof}
Let $x \in \operatorname{J}_R(R)$ and suppose $x \notin W_R(M)$. Then $IM = M$, where $I = Rx$. Because $I \subseteq J_R(R)$, by the Nakayama Lemma for content modules (Theorem \ref{NAKforcontentmodules}), $M = (0)$, a contradiction. Hence $x \in W_R(M)$.
\end{proof}

\begin{theorem}
Let $M$ be an $S$-semimodule. The containment $J_S(M) \subseteq N_S(M)$ always holds. Furthermore, the following statements are equivalent:
	\begin{enumerate}
		\item $M$ is a local semimodule (i.e., $|\MaxSupp(M)| = 1$).
		\item $J_S(M) = N_S(M)$.
		\item $N_S(M)$ is an ideal of $S$.
	\end{enumerate}
\end{theorem}

\begin{proof}
(1) $\Rightarrow$ (2) $\Rightarrow$ (3): If (1) holds, $\MaxSupp(M) = \{\mathfrak{m}\}$ for some $\mathfrak{m} \in \Max(S)$. Therefore, $J_S(M) = \mathfrak{m} = N_S(M)$, yielding (2). This trivially implies (3) since $J_S(M)$ is an intersection of ideals and thus an ideal of $S$.
	
\smallskip\noindent	(3) $\Rightarrow$ (1): Assume $N_S(M)$ is an ideal of $S$. Since $1 \notin \mathfrak{m}$ for all $\mathfrak{m} \in \MaxSupp(M)$, we have $1 \notin N_S(M)$, so $N_S(M)$ is a proper ideal. By Zorn's Lemma, there exists a maximal ideal $\mathfrak{m}_0$ of $S$ such that $N_S(M) \subseteq \mathfrak{m}_0$. For any $\mathfrak{m} \in \MaxSupp(M)$, we have $\mathfrak{m} \subseteq N_S(M)$, which gives the containment:
	\[\mathfrak{m} \subseteq N_S(M) \subseteq \mathfrak{m}_0.\]
	Because $\Supp(M)$ is upward closed (Theorem \ref{Suppupwardclosed}), $\mathfrak{m}_0 \in \Supp(M)$. The maximality of $\mathfrak{m}$ within $\Supp(M)$ then forces $\mathfrak{m} = \mathfrak{m}_0$. Since $\mathfrak{m}$ was chosen arbitrarily, $\MaxSupp(M) = \{\mathfrak{m}_0\}$, proving $M$ is local.
\end{proof}

\section{Small elements of a semiring with respect to its semimodule}\label{sec:smallelements}

In semiring theory, an element $a \in S$ is called small if $a+b \notin U(S)$ for all $b \notin U(S)$ \cite[p.~77]{Golan1999}. Denoting the set of non-units by $N_S(S) = S \setminus U(S)$, this translates to $a+N_S(S) \subseteq N_S(S)$. Note that this condition coincides with the definition of a superfluous (also known as small) element in a bounded distributive lattice $L$, where $a \in L$ is superfluous if $a \vee b = 1$ implies $b = 1$. Indeed, viewing $L$ as an idempotent semiring with addition as the join $\vee$, identity $1$, and non-units $N_L(L) = L \setminus \{1\}$, Golan's condition recovers this property precisely \cite[Ch.~7]{Calugareanu2000}. Recall that in the lattice $\mathcal{L}(M)$ of submodules of an $R$-module $M$, a submodule $S$ of $M$ is called superfluous (or small) if for any submodule $N$ of $M$, the condition $S + N = M$ implies $N = M$ \cite[Definition 6.1.11]{Bland2011}.

Similarly, in module theory over a commutative ring $R$, Yassemi \cite[Def.~1.8]{Yassemi1998} (see also \cite{Chademan1970}) introduced the subset 
\[
N'_R(M) = \{x \in N_R(M) \mid x + N_R(M) \subseteq N_R(M)\},
\] 
where $M$ is a unitary $R$-module and $N_R(M)$ is the union of maximal elements in $\Supp(M)$. Setting $M = R$ naturally recovers Golan's small elements for the ring $R$. These structural parallels motivate the following generalization to semimodules:

\begin{definition}\label{smallelementsdef}
	Let $M$ be an $S$-semimodule. The set of small elements of $S$ with respect to $M$ is defined as
	\[
	\sml_S(M) = \{x \in N_S(M) \mid x + N_S(M) \subseteq N_S(M)\}.
	\]
\end{definition}

\begin{remark}
It is worth noting that the concept of small elements has a natural counterpart in noncommutative ring theory. Naghipour and Yamini \cite{NaghipourYamini2004} introduced a generalization of the Jacobson radical for an associative ring $R$ with identity, denoted by $J^*(R)$. They defined this generalized radical as \[J^*(R) = \{x \in N(R) : x + N(R) \subseteq N(R)\},\] where $N(R)$ represents the set of non-left-invertible elements of $R$. This formulation is precisely the noncommutative ring-theoretic version of Yassemi's $N'_R(M)$ and the small elements of a semimodule, $\sml_S(M)$, developed in this paper.
\end{remark}

\begin{proposition}\label{smlsubmonoid}
	Let $M$ be an $S$-semimodule. Then $\sml_S(M)$ is an additive submonoid of $S$.
\end{proposition}

\begin{proof}
It is evident that $0 \in \sml_S(M)$. Let $a, b \in \sml_S(M)$. By definition, $a, b \in N_S(M)$. Take an arbitrary element $n \in N_S(M)$. Since $b \in \sml_S(M)$, we have $b + n \in N_S(M)$. Since $a \in \sml_S(M)$ and $b + n \in N_S(M)$, we have $a + (b + n) \in N_S(M)$. By associativity, $(a + b) + n \in N_S(M)$ for all $n \in N_S(M)$. Hence $a + b \in \sml_S(M)$.
\end{proof}

\begin{theorem}\label{smallelementsthm}
	Let $M$ be an $S$-semimodule. Then the following hold:
	\begin{enumerate}
		\item\label{smallelementsthmi} $J_S(M) \subseteq \sml_S(M) \subseteq N_S(M)$.
		\item $J_S(M) = \sml_S(M)$ if and only if $\sml_S(M)$ is an ideal of $S$.
		\item\label{smallelementsthmiii} If $M$ is a semi-local semimodule (i.e., $|\MaxSupp(M)| < \infty$) and every ideal in $\MaxSupp(M)$ is subtractive, then $J_S(M) = \sml_S(M)$.
		\item For any ideal $\mathfrak{a}$ of $S$, $\mathfrak{a} \subseteq \sml_S(M)$ if and only if $\mathfrak{a} \subseteq J_S(M)$.
	\end{enumerate}
\end{theorem}

\begin{proof}
	(1) The containment $\sml_S(M) \subseteq N_S(M)$ is true by definition. For $J_S(M) \subseteq \sml_S(M)$, let $x \in J_S(M)$ and $t \in N_S(M)$. By definition of $N_S(M)$, there exists $\mathfrak{m} \in \MaxSupp(M)$ such that $t \in \mathfrak{m}$. Since $x \in J_S(M) \subseteq \mathfrak{m}$, it follows that $x + t \in \mathfrak{m} \subseteq N_S(M)$. Thus, $x \in \sml_S(M)$.
	
	(2) The direct implication is trivial since $J_S(M)$ is an intersection of ideals. Conversely, assume $\sml_S(M)$ is an ideal. By (1), we only need to show $\sml_S(M) \subseteq J_S(M)$. Let $x \in \sml_S(M)$ and suppose $x \notin \mathfrak{p}$ for some $\mathfrak{p} \in \MaxSupp(M)$. Since elements of $\MaxSupp(M)$ are maximal ideals of $S$ (Proposition \ref{MaxSuppisMax}), $\mathfrak{p} + Sx = S$. Thus, $p + sx = 1$ for some $p \in \mathfrak{p}$ and $s \in S$. Because $\sml_S(M)$ is an ideal, $sx \in \sml_S(M)$. Since $p \in \mathfrak{p} \subseteq N_S(M)$, the stability of $\sml_S(M)$ implies $1 = sx + p \in N_S(M)$, which is a contradiction. Thus, $x \in J_S(M)$.
	
	(3) Let $\MaxSupp(M) = \{\mathfrak{m}_1, \mathfrak{m}_2, \dots, \mathfrak{m}_k\}$. Let $x \in \sml_S(M)$. Reordering if necessary, assume $x \in \bigcap_{i=1}^r \mathfrak{m}_i$ and $x \notin \bigcup_{i=r+1}^k \mathfrak{m}_i$. If $r < k$, the Prime Avoidance Theorem yields an element $y \in \bigcap_{i=r+1}^k \mathfrak{m}_i \setminus \bigcup_{i=1}^r \mathfrak{m}_i$. Note that $y \in N_S(M)$. Since $x \in \sml_S(M)$, we have $x + y \in N_S(M)$, meaning $x + y \in \mathfrak{m}_j$ for some $1 \le j \le k$. If $j \le r$, the subtractivity of $\mathfrak{m}_j$ alongside $x \in \mathfrak{m}_j$ forces $y \in \mathfrak{m}_j$, a contradiction. If $j > r$, the subtractivity of $\mathfrak{m}_j$ alongside $y \in \mathfrak{m}_j$ forces $x \in \mathfrak{m}_j$, a contradiction. Therefore, $r = k$, ensuring $x \in J_S(M)$.
	
	(4) $(\Leftarrow)$ This follows immediately from (1). 
	$(\Rightarrow)$ Let $\mathfrak{a} \subseteq \sml_S(M)$. For any $x \in \mathfrak{a}$, $Sx \subseteq \mathfrak{a} \subseteq \sml_S(M)$ because $\mathfrak{a}$ is an ideal. If $x \notin J_S(M)$, there exists $\mathfrak{p} \in \MaxSupp(M)$ such that $x \notin \mathfrak{p}$. As in (2), $p + sx = 1$ for some $p \in \mathfrak{p}$ and $s \in S$. Since $sx \in \sml_S(M)$ and $p \in N_S(M)$, their sum gives $1 \in N_S(M)$, yielding a contradiction. Thus, $x \in J_S(M)$.
\end{proof}

\begin{remark}\label{smallelementscontainmentstrict}

\begin{enumerate}
	\item Theorem \ref{smallelementsthm} provides a semimodule counterpart to Theorem~1.9 and Lemma~1.11 in \cite{Yassemi1998}. However, because additive inverses are generally absent in semirings and semimodules, standard ring-theoretic subtraction arguments cannot be employed, necessitating alternative proof strategies here.
	
	\item The containment in Theorem \ref{smallelementsthm}(\ref{smallelementsthmi}) may be strict. For the right-hand containment, let $M$ be a semi-local $S$-semimodule that is not a local semimodule, and assume its maximal elements of support are subtractive ideals. By Theorem \ref{smallelementsthm}(\ref{smallelementsthmiii}), we have $J_S(M) = \sml_S(M)$. However, because $M$ is not local, it has more than one maximal ideal in its support. The intersection of these distinct maximal ideals is strictly contained in their union, meaning $\sml_S(M) \subset N_S(M)$.
	
	Although a counterexample establishing the strictness of the left-hand containment $J_S(M) \subseteq \sml_S(M)$ in the context of modules over rings is already known (contributed by the present author; see Remark 1.10 and the Acknowledgement in \cite{Yassemi1998}), we provide here a proper semimodule example. To demonstrate that this strict containment can occur even in the semi-local case when the maximal ideals fail to be subtractive, consider the commutative semiring $S = \mathbb{N}_0 \times \mathbb{N}_0$ viewed as a semimodule over itself. The units of $S$ are $U(S)=\{(1,1)\}$, so $N_S(S)=S\setminus\{(1,1)\}$. The semiring has exactly two maximal ideals
	\[
	\mathfrak M_1 = \{(a,b)\in S \mid a\neq 1\},\qquad
	\mathfrak M_2 = \{(a,b)\in S \mid b\neq 1\},
	\]
	neither of which is subtractive. Their intersection gives
	\[
	J_S(S)=\mathfrak M_1\cap\mathfrak M_2 = \{(a,b)\in S \mid a\neq 1\text{ and }b\neq 1\}.
	\]
	A direct check shows that an element $(a,b)\in N_S(S)$ is small (i.e., lies in $\sml_S(S)$) if and only if it is not one of the two elements $(1,0)$ or $(0,1)$; equivalently, $(a,b)\neq (1,1),(1,0),(0,1)$. In particular, $(2,1)\in \sml_S(S)$ because $(2,1)+y\neq (1,1)$ for every $y\neq (1,1)$. However, $(2,1)\notin J_S(S)$ since its second component is $1$. Hence
	\[
	J_S(S)\subset \sml_S(S).
	\]
	This strict containment also highlights the necessity of the subtractivity condition in Theorem \ref{smallelementsthm}(\ref{smallelementsthmiii}).
	
	\item If $S$ is weak Gaussian (i.e., all prime ideals are subtractive; Theorem~19, \cite{Nasehpour2016}), then maximal ideals are subtractive. Thus, for any semi-local $S$-semimodule $M$, Theorem~\ref{smallelementsthm}(\ref{smallelementsthmiii}) gives $J_S(M)=\sml_S(M)$. The strict containment in item~(2) for $S=\mathbb{N}_0\times\mathbb{N}_0$, which is not weak Gaussian, shows that this condition is indispensable.
\end{enumerate}		
	
\end{remark}

\begin{theorem}
Let $S = A \uplus_{\ord} L$ be the overflow semiring of a positive information algebra $A$ and a join-semilattice $L$. Then the Jacobson radical $J_S(S)$, the union of maximal ideals $N_S(S)$, and the set of small elements $\sml_S(S)$ satisfy the following identities:
	$$J_S(S) = J_A(A) \cup L, \quad N_S(S) = N_A(A) \cup L, \quad \text{and} \quad \sml_S(S) = \sml_A(A) \cup L.$$
\end{theorem}

\begin{proof}
	According to \cite[Theorem 3.6]{Nasehpour2026v2}, the maximal ideals of $S$ are precisely of the form $\mathfrak{m} \cup L$ for $\mathfrak{m} \in \Max(A)$. Taking the intersection and union of all such maximal ideals immediately yields $J_S(S) = J_A(A) \cup L$ and $N_S(S) = N_A(A) \cup L$, respectively. Furthermore, $\sml_S(S) = \sml_A(A) \cup L$ \cite[Theorem 2.7]{Nasehpour2026v2}, completing the proof.
\end{proof}

\section{Weakly associated primes and zero-divisors}\label{sec:weaklyassociated}

Bourbaki defines a prime ideal $\mathfrak{p}$ of a commutative ring $R$ to be weakly associated with an $R$-module $M$ if there exists an element $x \in M$ such that $\mathfrak{p}$ is minimal among the prime ideals containing $\Ann(x)$ (see \cite[Chapter IV, \S1, Exercise 17, p.~289]{Bourbaki1989}). Analogously, we define weakly associated prime ideals of semimodules as follows.

\begin{definition}
Let $M$ be an $S$-semimodule. A prime ideal $\mathfrak{p} \in \Spec(S)$ is called a weakly associated with $M$ if there exists an element $m \in M$ such that $\mathfrak{p}$ is minimal among the prime ideals containing $\Ann(Sm)$. The set of all weakly associated prime ideals of $M$ is denoted by $\wAss_S(M)$.
\end{definition}

\begin{proposition}\label{wAsssubsetSupp}
Let $M$ be a nonzero $S$-semimodule. Then 
	\[
	\emptyset \neq \wAss_S(M) \subseteq \Supp(M).
	\]
\end{proposition}

\begin{proof}
Since $M \neq \{0\}$, choose $0 \neq m \in M$. As $M$ is unital, $\Ann(Sm)$ is a proper ideal of $S$, which by Zorn's Lemma admits a minimal prime ideal $\mathfrak{p}$ over it. By definition, $\mathfrak{p} \in \wAss_S(M)$, showing $\wAss_S(M) \neq \emptyset$. Moreover, if $\mathfrak{p} \in \wAss_S(M)$, then $\Ann(Sm) \subseteq \mathfrak{p}$ for some $m \in M$. This containment implies $\mathfrak{p} \in \Supp(M)$, completing the proof.
\end{proof}

\begin{theorem}\label{NoetherianAssequalswAss}
If $M$ is an $S$-semimodule, then $\Ass_S(M) \subseteq \wAss_S(M)$. Moreover, if $S$ is Noetherian, then $\Ass_S(M) = \wAss_S(M)$.
\end{theorem}

\begin{proof}
Let $\mathfrak{p} \in \Ass_S(M)$. By definition, $\mathfrak{p} = \mathrm{Ann}_S(x)$ for some non-zero $x \in M$. Since $\mathfrak{p}$ is a prime ideal, it is trivially the unique minimal prime ideal containing $\mathrm{Ann}_S(x)$, which implies $\mathfrak{p} \in \wAss_S(M)$. This establishes the inclusion $\Ass_S(M) \subseteq \wAss_S(M)$.
	
For the second part, assume that $S$ is Noetherian and let $\mathfrak{p} \in \wAss_S(M)$. By definition, there exists an element $x \in M \setminus \{0\}$ such that $\mathfrak{p}$ is a minimal prime ideal containing $I = \mathrm{Ann}_S(x)$. We aim to show that $\mathfrak{p}$ is the annihilator of some non-zero element in $M$. Consider the localization $S_{\mathfrak{p}}$ of $S$ at $\mathfrak{p}$. Since $\mathfrak{p}$ is minimal over $I$, the extension $\mathfrak{p} S_{\mathfrak{p}}$ is the unique prime ideal of $S_{\mathfrak{p}}$ containing $I S_{\mathfrak{p}}$. Consequently, the radical of $I S_{\mathfrak{p}}$ in $S_{\mathfrak{p}}$ is exactly $\mathfrak{p} S_{\mathfrak{p}}$.
	
Because $S$ is Noetherian, the ideal $\mathfrak{p}$ is finitely generated, which implies $\mathfrak{p} S_{\mathfrak{p}}$ is finitely generated in $S_{\mathfrak{p}}$. Since $\mathfrak{p} S_{\mathfrak{p}} = \sqrt{I S_{\mathfrak{p}}}$ and is finitely generated, by Proposition 7.31 in \cite{Golan1999} there exists an integer $n \ge 1$ such that $(\mathfrak{p} S_{\mathfrak{p}})^n \subseteq I S_{\mathfrak{p}}$. Let $n$ be the smallest such positive integer. By the minimality of $n$, there exists an element $y \in (\mathfrak{p} S_{\mathfrak{p}})^{n-1}$ (where $(\mathfrak{p} S_{\mathfrak{p}})^0 = S_{\mathfrak{p}}$) such that $y \notin I S_{\mathfrak{p}}$, but $\mathfrak{p} S_{\mathfrak{p}} \cdot y \subseteq I S_{\mathfrak{p}}$. We can write $y = c/s$ for some $c \in S$ and $s \in S \setminus \mathfrak{p}$. Since $y \notin I S_{\mathfrak{p}}$ and $s$ is a unit in $S_{\mathfrak{p}}$, it follows that $c/1 \notin I S_{\mathfrak{p}}$. 
	
Let $\mathfrak{p}$ be generated by $\{p_1, p_2, \dots, p_k\}$. For each $1 \le i \le k$, we have $(p_i/1)(c/1) \in I S_{\mathfrak{p}}$. By the definition of fractions over a semiring, this means there exists $u_i \in S \setminus \mathfrak{p}$ such that $u_i p_i c \in I$. Define $t = u_1 u_2 \dots u_k$. Because $\mathfrak{p}$ is prime and $u_i \notin \mathfrak{p}$, their product $t$ lies in $S \setminus \mathfrak{p}$. We now have $t \mathfrak{p} c \subseteq I$, which can be rewritten as $\mathfrak{p}(tc) \subseteq I$. Let $z = tc$. Since $t \in S\setminus \mathfrak{p}$ and $c/1 \notin I S_{\mathfrak{p}}$, it follows that $z/1 \notin I S_{\mathfrak{p}}$. This ensures $z \notin I$, meaning $zx \neq 0$. By construction, $\mathfrak{p} z \subseteq I = \mathrm{Ann}_S(x)$, which immediately yields $\mathfrak{p} \subseteq \mathrm{Ann}_S(zx)$. We claim this containment is an equality. 
	
Let $a \in \mathrm{Ann}_S(zx)$. Then $azx = 0$, so $az \in I$. In the localization $S_{\mathfrak{p}}$, this gives $(a/1)(z/1) \in I S_{\mathfrak{p}}$. Assume for the sake of contradiction that $a \notin \mathfrak{p}$, meaning $a \in S \setminus \mathfrak{p}$. Since $az/1 \in I S_{\mathfrak{p}}$, there exist $x' \in I$ and $u' \in S \setminus \mathfrak{p}$ such that $az/1 = x'/u'$. This equality in $S_{\mathfrak{p}}$ means there exists $v \in S \setminus \mathfrak{p}$ such that $v(u'az) = v(x' \cdot 1) \in I$. Let $w = vu'a$. Since $v, u', a \in S \setminus \mathfrak{p}$ and $S \setminus \mathfrak{p}$ is multiplicatively closed, $w \in S \setminus \mathfrak{p}$. However, $wz \in I$ implies $z/1 = wz/w \in I S_{\mathfrak{p}}$, which contradicts our earlier deduction that $z/1 \notin I S_{\mathfrak{p}}$. Therefore, our assumption must be false, and $a \in \mathfrak{p}$. This proves that $\mathrm{Ann}_S(zx) \subseteq \mathfrak{p}$. We conclude that $\mathfrak{p} = \mathrm{Ann}_S(zx)$. Since $zx \neq 0$, $\mathfrak{p}$ is the annihilator of a non-zero element in $M$, proving that $\mathfrak{p} \in \Ass_S(M)$. Hence, $\Ass_S(M) = \wAss_S(M)$, as claimed.
\end{proof}

\begin{theorem}\label{polynomialwass}
Let $M$ be an $S$-semimodule and $\Gamma$ a commutative, cancellative, and torsion-free monoid. If $\mathfrak{p} \in \wAss_S(M)$ is a subtractive prime ideal of $S$, then $\mathfrak{p}[\Gamma] \in \wAss_{S[\Gamma]}(M[\Gamma])$.
\end{theorem}

\begin{proof}
	Let $\mathfrak{p} \in \wAss_S(M)$ be a subtractive prime ideal. By definition, there exists an element $m \in M$ such that $\mathfrak{p}$ is a minimal prime ideal containing $\Ann(Sm)$. Consider $m$ as a constant polynomial in the $S[\Gamma]$-semimodule $M[\Gamma]$. The cyclic subsemimodule generated by $m$ in $M[\Gamma]$ is $S[\Gamma]m$. An element \[f = s_0 X^{\alpha_0}+ s_1X^{\alpha_1} + \dots + s_kX^{\alpha_k} \in S[\Gamma]\] annihilates $m$ if and only if $s_i m = 0$ for all $0 \le i \le k$. Consequently, the annihilator of $S[\Gamma]m$ in $S[\Gamma]$ is exactly the extension of the annihilator of $Sm$ in $S$:
	\[
	\Ann(S[\Gamma]m) = (\Ann(Sm))[\Gamma].
	\]
	Because $\mathfrak{p}$ is a subtractive prime ideal of $S$, its extension $\mathfrak{p}[\Gamma]$ is a prime ideal of $S[\Gamma]$ \cite[Theorem 2.3]{Nasehpour2021}. Furthermore, since $\Ann(Sm) \subseteq \mathfrak{p}$, it immediately follows that 
	\[
	(\Ann(Sm))[\Gamma] \subseteq \mathfrak{p}[\Gamma].
	\]
	To establish minimality, assume there exists a prime ideal $\mathfrak{q}$ of $S[\Gamma]$ such that 
	\[
	(\Ann(Sm))[\Gamma] \subseteq \mathfrak{q} \subseteq \mathfrak{p}[\Gamma].
	\]
	Contracting these ideals to the base semiring $S$ yields:
	\[
	\Ann(Sm) \subseteq \mathfrak{q} \cap S \subseteq \mathfrak{p}.
	\]
	Since $\mathfrak{q}$ is a prime ideal of $S[\Gamma]$, its contraction $\mathfrak{q} \cap S$ is a prime ideal of $S$. However, $\mathfrak{p}$ is minimal over $\Ann(Sm)$. Thus, the intermediate prime ideal $\mathfrak{q} \cap S$ must equal $\mathfrak{p}$, meaning \[\mathfrak{p} = \mathfrak{q} \cap S \subseteq \mathfrak{q}.\] Because $\mathfrak{q}$ is an ideal of $S[\Gamma]$, it absorbs multiplication by the indeterminate $X$, which forces it to contain all elements with coefficients chosen from $\mathfrak{p}$. This implies $\mathfrak{p}[\Gamma] \subseteq \mathfrak{q}$. Combining this with our initial assumption gives $\mathfrak{q} = \mathfrak{p}[\Gamma]$. Therefore, $\mathfrak{p}[\Gamma]$ is a minimal prime ideal containing $\Ann(S[\Gamma]m)$, proving that $\mathfrak{p}[\Gamma] \in \wAss_{S[\Gamma]}(M[\Gamma])$.
\end{proof}

\begin{corollary}\label{weakgaussianpolynomialwass}
If $S$ is a weak Gaussian semiring, $M$ is an $S$-semimodule, and $\Gamma$ is a commutative, cancellative, and torsion-free monoid, then for every $\mathfrak{p} \in \wAss_S(M)$, we have $\mathfrak{p}[\Gamma] \in \wAss_{S[\Gamma]}(M[\Gamma])$.
\end{corollary}

\begin{proof}
	Let $\mathfrak{p} \in \wAss_S(M)$. By definition, $\mathfrak{p}$ is a prime ideal of $S$. Because $S$ is a weak Gaussian semiring, every prime ideal of $S$ is subtractive (see \cite[Theorem 19]{Nasehpour2016}). Since $\mathfrak{p}$ is subtractive, Theorem \ref{polynomialwass} directly implies that $\mathfrak{p}[\Gamma] \in \wAss_{S[\Gamma]}(M[\Gamma])$.
\end{proof}

\begin{remark}
We note that Theorem \ref{polynomialwass} serves as the weakly associated analogue to earlier results concerning classical associated primes. The counterpart for semigroup modules over commutative rings was established by the author in \cite{Nasehpour2011KMJ}, while the semimodule generalization for associated primes was proved in \cite[Corollary 2.6]{Nasehpour2021}. Moreover, Theorem 4 of \cite{Nasehpour2010} also investigates the stability of associated primes under ``content extensions''.
\end{remark}

\begin{definition}
Let $M$ be an $S$-semimodule. The set of zero-divisors of $M$, denoted $Z_S(M)$, is defined as:
	\[
	Z_S(M) = \{s \in S \mid \text{there exists } m \in M \setminus \{0_M\} \text{ such that } sm = 0_M\}.
	\]
\end{definition}

\begin{remark}
The author~\cite[Corollary~2.10]{Nasehpour2021} established that if $S$ is a Noetherian semiring and $M$ is an $S$-semimodule, then the set of zero-divisors $Z_S(M)$ is the union of all associated prime ideals of $M$. However, it is a well-known fact in module theory that if the underlying ring is not Noetherian, $\Ass_R(M)$ can be empty, causing this classical identity to fail and here is the proof:

\begin{proof}
Let $k$ be a field and consider the non-Noetherian ring \[R = k[x_1, x_2, \dots]/(x_1^2, x_2^2, \dots)\] as a module over itself. It is straightforward to see that the ideal \[\mathfrak{m} = (x_1, x_2, \dots)\] is the unique prime ideal of $R$ and equals to $Z(R)$. For any nonzero $f \in R$, $\Ann(f) \subset \mathfrak{m}$ because $f$ involves only finitely many variables, meaning any variable $x_i$ not appearing in $f$ satisfies $x_i \notin \Ann(f)$. Thus, $\mathfrak{m}$ cannot be realized as the annihilator of an element, yielding $\Ass_R(R) = \emptyset$ and breaking the classical zero-divisor union identity. 
\end{proof} To resolve this structural limitation, one often turns to weakly associated primes. Analogous to the ring-theoretic setting, we show here that for any $S$-semimodule $M$, $Z_S(M)$ always equals the union of its weakly associated prime ideals.
\end{remark}

\begin{theorem}\label{characterizationzdviawass}
	Let $M$ be an $S$-semimodule. Then
	\[
	Z_S(M) = \bigcup_{\mathfrak{p} \in \wAss_S(M)} \mathfrak{p}.
	\]
\end{theorem}

\begin{proof}
	For $(\subseteq)$, let $s \in Z_S(M)$. Then $sm = 0$ for some $0 \neq m \in M$, which implies $s \in \Ann(Sm)$. Since $1 \cdot m = m \neq 0$, the annihilator $\Ann(Sm)$ is a proper ideal of $S$. By Zorn's lemma, there exists a minimal prime ideal $\mathfrak{p}$ over $\Ann(Sm)$. By definition, $\mathfrak{p} \in \wAss_S(M)$, and since $\Ann(Sm) \subseteq \mathfrak{p}$, we obtain $s \in \mathfrak{p}$.
	
	For $(\supseteq)$, let $s \in \mathfrak{p} \in \wAss_S(M)$. By definition, $\mathfrak{p}$ is a minimal prime ideal over $\Ann(Sm)$ for some $m \in M$. According to \cite[Theorem 3.5]{Nasehpour2018}, since $s \in \mathfrak{p}$, there exist an element $t \notin \mathfrak{p}$ and an integer $k \ge 1$ such that $t s^k \in \Ann(Sm)$, which yields $t s^k m = 0$. Choose a pair $(t, k)$ with $t \notin \mathfrak{p}$ and $k \ge 1$ such that $t s^k m = 0$ with $k$ minimal. If $k = 1$, then $s(tm) = 0$. Note that $tm \neq 0$, because otherwise $t \in \Ann(m) = \Ann(Sm) \subseteq \mathfrak{p}$, a contradiction. If $k > 1$, we define $m' := t s^{k-1} m$. By the minimality of $k$, it follows that $m' \neq 0$, and we clearly have $s m' = t s^k m = 0$. In either case, $s$ annihilates a nonzero element of $M$, proving $s \in Z_S(M)$.
\end{proof}

\begin{corollary}\label{zerodivisorssubsetnonunits}
	Let $M$ be an $S$-semimodule. Then $Z_S(M) \subseteq N_S(M)$ and the equality $Z_S(M) = N_S(M)$ holds if $M$ is nonzero and $\Supp(M) \subseteq \Max(S)$.
\end{corollary}

\begin{proof}
By Theorem \ref{characterizationzdviawass}, $Z_S(M) = \bigcup_{\mathfrak{p} \in \wAss_S(M)} \mathfrak{p}$. Since $\wAss_S(M) \subseteq \Supp(M)$ by Proposition \ref{wAsssubsetSupp}, and every prime ideal in $\Supp(M)$ is contained in some maximal element of $\Supp(M)$ by Theorem \ref{primeinmaxsupp}, it follows that every element of $Z_S(M)$ lies in some $\mathfrak{m} \in \MaxSupp(M)$. Thus $Z_S(M) \subseteq N_S(M)$.
	
Now, let $M$ be nonzero with $\Supp(M) \subseteq \Max(S)$. Since every prime in $\Supp(M)$ is maximal, $\MaxSupp(M) = \Supp(M)$ (Proposition \ref{MaxSuppisMax}). We claim $\Supp(M) \subseteq \wAss_S(M)$. Indeed, if $\mathfrak{m} \in \Supp(M)$, then $\Ann(Sm) \subseteq \mathfrak{m}$ for some $m$. Suppose $\Ann(Sm)$ were contained in a strictly smaller prime ideal $\mathfrak{p} \subset \mathfrak{m}$. Then $\mathfrak{p} \in \Supp(M)$. However, since $\Supp(M) \subseteq \Max(S)$, $\mathfrak{p}$ would be a maximal ideal of $S$, contradicting $\mathfrak{p} \subset \mathfrak{m}$ (as $\mathfrak{m}$ is also maximal). Hence $\mathfrak{m}$ is minimal over $\Ann(Sm)$, so $\mathfrak{m} \in \wAss_S(M)$. The reverse inclusion follows from Proposition \ref{wAsssubsetSupp}. Thus $\wAss_S(M) = \MaxSupp(M)$, and Theorem \ref{characterizationzdviawass} yields the result.
\end{proof}

\begin{theorem}\label{monoidzerodivisorsfiniteunion}
Let $M$ be an $S$-semimodule, and let $\Gamma$ be a commutative, cancellative, torsion-free monoid. If $Z_S(M)=\bigcup_{i=1}^n \mathfrak{p}_i$ for subtractive primes $\mathfrak{p}_i\in\wAss_S(M)$, then
\[
Z_{S[\Gamma]}(M[\Gamma])=\bigcup_{i=1}^n \mathfrak{p}_i[\Gamma].
\]
\end{theorem}

\begin{proof}
By hypothesis, $\mathfrak{p}_i \in \wAss_S(M)$ and is a subtractive prime ideal for each $1 \le i \le n$. Since $\Gamma$ is a commutative, cancellative, and torsion-free monoid, Theorem \ref{polynomialwass} guarantees that
	\[
	\mathfrak{p}_i[\Gamma] \in \wAss_{S[\Gamma]}(M[\Gamma]).
	\]
	By Theorem \ref{characterizationzdviawass}, the set of zero-divisors of any semimodule is the union of its weakly associated prime ideals. Therefore,
	\[
	\bigcup_{i=1}^n \mathfrak{p}_i[\Gamma] \subseteq Z_{S[\Gamma]}(M[\Gamma]).
	\] For the reverse inclusion, let $f \in Z_{S[\Gamma]}(M[\Gamma])$. By Theorem 2.1 in \cite{Nasehpour2021}, there exists a nonzero element $m \in M$ such that $fm = 0_{M[\Gamma]}$. Consequently, $m$ annihilates every coefficient of $f$, so $c(f)m = 0_M$. Thus every element of $c(f)$ is a zero-divisor on $M$, i.e.,
	\[
	c(f) \subseteq Z_S(M) = \bigcup_{i=1}^n \mathfrak{p}_i.
	\] By Theorem 3.3 in \cite{Nasehpour2025}, an ideal contained in a finite union of subtractive prime ideals must be entirely contained within at least one of those prime ideals. Hence, there exists an index $k \in \{1, \dots, n\}$ such that
	\[
	c(f) \subseteq \mathfrak{p}_k.
	\]
	Therefore every coefficient of $f$ belongs to $\mathfrak{p}_k$, which by definition means $f \in \mathfrak{p}_k[\Gamma]$. Thus,
	\[
	Z_{S[\Gamma]}(M[\Gamma]) \subseteq \bigcup_{i=1}^n \mathfrak{p}_i[\Gamma].
	\] Combining both inclusions yields the desired equality.
\end{proof}

%\subsection*{Acknowledgments}

\end{document}